\documentclass{amsart}

\usepackage{amsmath,amssymb}
\usepackage[hidelinks]{hyperref}

\allowdisplaybreaks
\hypersetup{
  pdftitle={Lie-Hermitian manifolds with compact Lie algebra and constant Chern or Bismut holomorphic sectional curvature},
  pdfauthor={Junpeng Li},
  pdfsubject={Hermitian geometry and compact Lie algebras},
  pdfkeywords={Hermitian manifolds, Chern connection, Bismut connection, holomorphic sectional curvature, Lie-Hermitian manifolds, compact Lie algebras}
}

\numberwithin{equation}{section}

\theoremstyle{plain}
\newtheorem{theorem}{Theorem}[section]
\newtheorem{proposition}[theorem]{Proposition}
\newtheorem{lemma}[theorem]{Lemma}

\theoremstyle{definition}

\theoremstyle{remark}
\newtheorem{remark}[theorem]{Remark}

\newcommand{\R}{\mathbb R}

\newcommand{\fg}{\mathfrak g}
\newcommand{\fh}{\mathfrak h}

\newcommand{\ad}{\operatorname{ad}}

\title[Lie-Hermitian manifolds]
{Lie-Hermitian manifolds with compact Lie algebra and constant Chern or Bismut holomorphic sectional curvature}

\author{Junpeng Li}
\address{School of Mathematical Sciences, Zhejiang Normal University, Jinhua, Zhejiang 321004, China}
\email{junpengli@zjnu.edu.cn}


\begin{document}

\begin{abstract}
We consider Lie-Hermitian manifolds with compact Lie algebra and constant Chern or Bismut holomorphic sectional curvature. We prove that the constant must be zero in both cases. In the Chern case, the underlying Lie algebra is abelian, so the metric is Chern flat and the manifold is a complex torus. In the Bismut case, the Bismut connection is flat.
\end{abstract}

\maketitle
\thispagestyle{plain}
\pagestyle{plain}

% ------------------------------------------------------------
\section{Introduction}

Let $(M^n,J,g)$ be a Hermitian manifold, and let $R^c$ denote the
curvature tensor of its Chern connection. The \emph{Chern holomorphic
sectional curvature} is defined by
\[
H^c(X)=\frac{R^c(X,\bar X,X,\bar X)}{|X|^4},
\qquad 0\neq X\in T^{1,0}M.
\]

When $g$ is K\"ahler, $H^c$ determines the full curvature tensor.
By the classical theorem of Hawley and Igusa
\cite{Hawley1953,Igusa1954}, every complete simply connected K\"ahler
manifold with constant holomorphic sectional curvature is, up to
scaling, holomorphically isometric to
\(\mathbb{CP}^n\), \(\mathbb{C}^n\), \(\mathbb{CH}^n\),
equipped respectively with the Fubini--Study, Euclidean, and complex
hyperbolic metrics. These are the simply connected complex space forms.

For a general Hermitian metric, $R^c$ does not satisfy all the
K\"ahler symmetries, and $H^c$ determines only its symmetrized part.
The original conjecture for compact Hermitian manifolds stated that
if $H^c\equiv c$, then $g$ is K\"ahler when $c\ne0$ and Chern flat when
$c=0$. See \cite{ZhengSurvey} for its history and further references.

Both conclusions hold in complex dimension two. Balas and
Gauduchon \cite{BalasGauduchon1985} proved the case $c\leq0$, while
Apostolov, Davidov and Mu\v{s}karov
\cite{ApostolovDavidovMuskarov1996} proved the case $c>0$.

In higher dimensions, several special cases have been proved.
Davidov, Grantcharov and Mu\v{s}karov
\cite{DavidovGrantcharovMuskarov2009} proved the conjecture for the
natural Hermitian metrics on twistor spaces. Chen, Chen and Nie
\cite{ChenChenNie2021} proved the nonpositive case for compact locally
conformally K\"ahler manifolds, and Huang and Wan
\cite{HuangWan2026} later proved the positive case.
Tang \cite{Tang2021} proved the conjecture for Chern K\"ahler-like
metrics, while Rao and Zheng \cite{RaoZheng2022} proved it for Bismut
K\"ahler-like metrics. For compact balanced threefolds, Ma and Nie
\cite{MaNie2024} proved the case $c\leq0$ under the normality
assumption. Chen and the author \cite{ChenLi2026} later removed
this assumption. Chen and Zheng \cite{ChenZhengBTP} proved the
conjecture for compact Bismut torsion-parallel manifolds that are either
non-balanced or of complex dimension three. Wang and Zheng
\cite{WangZheng2026} proved the balanced Bismut torsion-parallel
case in complex dimension four and later extended it to
arbitrary dimensions \cite{WangZhengBalancedBTP2026}.

There are also results under other curvature conditions.
Zhou and Zheng \cite{ZhouZheng2022} proved that compact
Hermitian threefolds with vanishing real bisectional curvature are
Chern flat. Broder and Tang \cite{BroderTang2025} showed that
pluriclosed metrics with vanishing Chern holomorphic sectional
curvature on compact K\"ahlerian manifolds are flat K\"ahler metrics.

In complex dimension three, Qin and Tian \cite{QinTian2026} proved
the case $c\ne0$, and Chen and Zheng \cite{ChenZhengThreefolds2026}
proved the case $c=0$.

Wang and Zheng \cite[Main Theorem]{WangZhengNonzero2026} proved
the case $c\ne0$ in all dimensions. For $c=0$, Qin and Tian
\cite{QinTian2026} constructed compact balanced Hermitian manifolds
with $H^c\equiv0$ and $R^c\not\equiv0$ in every complex dimension
$n\geq7$.

We now consider whether a Lie-Hermitian manifold with $H^c\equiv0$
must be Chern flat. A \emph{Lie-Hermitian manifold} is a compact
quotient \(M=\Gamma\backslash\widetilde G\), where $\widetilde G$ is
a connected simply connected Lie group,
$\Gamma\subset\widetilde G$ is a discrete subgroup, and both $J$ and
$g$ are induced by left-invariant tensors on $\widetilde G$.

In this setting, constant Chern holomorphic sectional curvature is
known to imply Chern flatness for several classes of solvable Lie
algebras. Li and Zheng \cite{LiZhengNilmanifolds} proved this for
complex nilmanifolds, and Huang and Zheng \cite{HuangZheng2025}
proved it for solvmanifolds whose commutator algebra is $J$-invariant.
Li and Zheng \cite{LiZheng2025} also proved this when the Lie algebra
is almost abelian or contains a $J$-invariant abelian ideal of real
codimension two. More recently, Chen and Zheng
\cite{ChenZhengCodimensionTwo2026} removed the $J$-invariance
assumption on the abelian ideal for unimodular Hermitian Lie
algebras. Thus the constant is zero in each of these cases.

In this paper, we consider Lie-Hermitian manifolds with compact Lie
algebra.

\begin{theorem}\label{thm:main}
Let $(M=\Gamma\backslash\widetilde G,J,g)$ be a Lie-Hermitian
manifold with compact Lie algebra
$\fg=\operatorname{Lie}(\widetilde G)$. If the Chern holomorphic
sectional curvature is constant, $H^c\equiv c$, then $c=0$ and
$\fg$ is abelian. Consequently, $M$ is a complex torus and $g$
is Chern flat.
\end{theorem}

When $c\leq0$, applying the calculation in the proof of
Lemma~\ref{lem:D1-vanishing} to $H^c\equiv c$ gives $c=0$ directly.
Theorem~\ref{thm:abelian-flat} then gives the conclusion. This proves
the nonpositive case independently of the theorem of Wang and Zheng.

We also show that a compact quotient with a left-invariant complex
structure admits no Hermitian metric with everywhere strictly negative
Chern holomorphic sectional curvature
(Proposition~\ref{prop:no-negative-chern}). The curvature may be
nonconstant.

We also study constant Bismut holomorphic sectional curvature.
Chen and Zheng \cite{ChenZheng2022} proved that, if a compact Hermitian
surface has $H^B\equiv c$, then the metric is K\"ahler when $c\neq0$
and Bismut flat when $c=0$. In higher dimensions, they also proved
that $H^B\equiv0$ implies $R^B=0$ for complex nilmanifolds with
nilpotent complex structures and for compact Bismut K\"ahler-like
manifolds. However, this does not hold in general. For example, the
standard Hopf metrics in complex dimension $n\geq3$ have $H^B\equiv0$
but $R^B\not\equiv0$ (see \cite{ChenZheng2022}).
For Lie-Hermitian manifolds with compact Lie algebra, we prove the
following theorem.

\begin{theorem}\label{thm:bismut}
Let $(M=\Gamma\backslash\widetilde G,J,g)$ be a Lie-Hermitian
manifold with compact Lie algebra
$\fg=\operatorname{Lie}(\widetilde G)$. If the Bismut holomorphic
sectional curvature is constant, $H^B\equiv c$, then
\(c=0\), \(R^B=0\).
\end{theorem}

Wang, Yang and Zheng \cite{WangYangZheng2020} proved that every
compact Hermitian manifold with flat Bismut connection has a finite
unbranched cover that is a local Samelson space. The universal cover
of a local Samelson space is a simply connected Lie group with a
bi-invariant metric and a compatible left-invariant complex structure.
Thus the manifold in Theorem~\ref{thm:bismut} has such a finite cover.

In Section~2, we give the curvature formulas used below.
In Section~3, we discuss compact Lie algebras with complex structures.
We prove Theorems~\ref{thm:main} and~\ref{thm:bismut} in
Sections~4 and~5, respectively.

\subsection*{Acknowledgments}
I thank my advisor, Professor Xiaolan Nie, for her guidance and
helpful discussions.

\subsection*{Use of AI}
I used ChatGPT and OpenAI Codex to help develop the proofs,
identify possible errors, and revise the exposition.
I independently checked the mathematical arguments and cited
results and take full responsibility for the paper.
\section{Preliminaries}
% Basic definitions and notation.

Let \((M^n,J,g)\) be a Hermitian manifold. Denote by \(\nabla\) a Hermitian connection, and by
\(T^{\nabla}\) and \(R^{\nabla}\) its torsion and curvature tensors. Thus
\[
\begin{aligned}
T^{\nabla}(X,Y)&=\nabla_XY-\nabla_YX-[X,Y],\\
\text{and}\qquad R^{\nabla}(X,Y)Z
&=\nabla_X\nabla_YZ-\nabla_Y\nabla_XZ-\nabla_{[X,Y]}Z.
\end{aligned}
\]
For type \((1,0)\) tangent vectors, we write
\(R^{\nabla}(X,\bar Y,Z,\bar W) = \left\langle R^{\nabla}(X,\bar Y)Z,\bar W\right\rangle\).
The holomorphic sectional curvature of \(\nabla\) is defined by
\begin{equation}\label{eq:H}
H^{\nabla}(X)
=
\frac{R^{\nabla}(X,\bar X,X,\bar X)}{|X|^4},
\qquad
0\neq X\in T^{1,0}M.
\end{equation}

Let \(e=\{e_1,\ldots,e_n\}\) be a local unitary frame of \(T^{1,0}M\). We write
\(R^{\nabla}_{i\bar j k\bar\ell} = R^{\nabla}(e_i,\bar e_j,e_k,\bar e_\ell)\).
Define the symmetrized curvature tensor by
\[
\widehat R^{\nabla}_{i\bar j k\bar\ell}
=
\frac14
\left(
R^{\nabla}_{i\bar j k\bar\ell}
+
R^{\nabla}_{k\bar j i\bar\ell}
+
R^{\nabla}_{i\bar\ell k\bar j}
+
R^{\nabla}_{k\bar\ell i\bar j}
\right).
\]

By polarization, we have the following lemma.

\begin{lemma}[{\cite[Section~2]{ChenZheng2025}}]
Let \((M^n,J,g)\) be a Hermitian manifold. Then \(H^{\nabla}\equiv c\) if and only if
\begin{equation}\label{eq:polarization}
\widehat R^{\nabla}_{i\bar j k\bar\ell}
=
\frac c2
\left(
\delta_{ij}\delta_{k\ell}
+
\delta_{i\ell}\delta_{kj}
\right).
\end{equation}
\end{lemma}

We use the curvature convention in \cite[Section~2]{ChenZheng2025}.
Denote by $\nabla^c$ and $\nabla^B$ the Chern and Bismut connections,
respectively. We write
\(T^c=T^{\nabla^c}\), \(R^c=R^{\nabla^c}\), \(H^c=H^{\nabla^c}\),
and
\(T^B=T^{\nabla^B}\), \(R^B=R^{\nabla^B}\), \(H^B=H^{\nabla^B}\).
Both connections preserve $g,J$. The Chern connection satisfies
$T^c(X,\bar Y)=0$ for vectors $X,Y$ of type $(1,0)$, and
$g(T^B(X,Y),Z)$ is a three-form. In the Chern case, the preceding
curvature characterization is also given in
\cite[Proposition~3.4]{ChenChenNie2021}.

\begin{remark}
In the K\"ahler case, the Chern holomorphic sectional curvature determines the full curvature tensor.
For a general Hermitian metric, it only determines the symmetrized tensor \(\widehat R^{c}\).
This is one of the main sources of difficulty in the non-K\"ahler setting.
\end{remark}

Let \(\widetilde G\) be a connected, simply connected Lie group with Lie
algebra \(\mathfrak g\), equipped with a left-invariant complex structure
\(J\) and a compatible left-invariant metric \(g\). A left-invariant
metric on \(\widetilde G\) is determined by an inner product on
\(\mathfrak g\), while a left-invariant complex structure is determined
by an endomorphism \(J\) of \(\mathfrak g\) satisfying \(J^2=-I\) and the
integrability condition
\[
[x,y]-[Jx,Jy]+J[Jx,y]+J[x,Jy]=0,
\qquad x,y\in\mathfrak g.
\]
Let
\(\mathfrak g_{\mathbb C} = \mathfrak g^{1,0}\oplus \mathfrak g^{0,1}\)
be the decomposition into the \((1,0)\)- and \((0,1)\)-parts, where
\(\mathfrak g^{1,0} = \{ x - \sqrt{-1} J x \mid x \in\mathfrak g \}\)
and \(\mathfrak g^{0,1} = \overline{\mathfrak g^{1,0}}\).
The integrability of \(J\) is equivalent to
\([\mathfrak g^{1,0},\mathfrak g^{1,0}] \subset \mathfrak g^{1,0}\).
We extend \(g\) complex bilinearly to \(\mathfrak g_{\mathbb C}\).
Then
\(g\bigl(\mathfrak g^{1,0},\mathfrak g^{1,0}\bigr) = g\bigl(\mathfrak g^{0,1},\mathfrak g^{0,1}\bigr) =0\).
Thus the only possibly nonzero pairings are between
\(\mathfrak g^{1,0}\) and \(\mathfrak g^{0,1}\).

We call a compact Hermitian manifold \(M=\Gamma\backslash\widetilde G\) a Lie-Hermitian manifold if the
complex structure and the metric on \(M\) lift to left-invariant tensors on \(\widetilde G\). In this case
we shall identify left-invariant vector fields on \(\widetilde G\) with elements of \(\mathfrak g_{\mathbb C}\).

Let \(e=\{e_1,\ldots,e_n\}\) be a unitary frame of \(\mathfrak g^{1,0}\), and let
\(\varphi=\{\varphi^1,\ldots,\varphi^n\}\)
be the coframe dual to \(e\). Following the notation in \cite{VezzoniYangZheng2019,LiZheng2025}, we define
\[
C^j_{ik}
=
\left\langle [e_i,e_k],\bar e_j\right\rangle,
\qquad
D^j_{ik}
=
\left\langle [\bar e_j,e_k],e_i\right\rangle.
\]
Thus
\([e_i,e_k] = \sum_j C^j_{ik}e_j\),
and

\begin{equation}\label{eq:brackets}
[e_i,\bar e_k]
=
\sum_j
\left(
\overline{D^i_{jk}}\,e_j
-
D^k_{ji}\,\bar e_j
\right).
\end{equation}

In dual terms, the above is equivalent to the first structure equation
\[
d\varphi^i
=
-\frac12
\sum_{j,k=1}^n
C^i_{jk}\varphi^j\wedge\varphi^k
-
\sum_{j,k=1}^n
\overline{D^j_{ik}}\,
\varphi^j\wedge\bar\varphi^k,
\qquad 1\le i\le n.
\]

The Jacobi identity gives the following relations; see also
\cite[Lemma 2.1]{VezzoniYangZheng2019} and \cite[(9)]{LiZheng2025}:
\begin{equation}\label{eq:jacobi-CD}
\left\{
\begin{aligned}
&\sum_{r=1}^n
\left(
C^r_{ij}C^\ell_{rk}
+
C^r_{jk}C^\ell_{ri}
+
C^r_{ki}C^\ell_{rj}
\right)
=0,
\\
&\sum_{r=1}^n
\left(
C^r_{ik}D^\ell_{jr}
+
D^r_{ji}D^\ell_{rk}
-
D^r_{jk}D^\ell_{ri}
\right)
=0,
\\
&\sum_{r=1}^n
\left(
 C^r_{ik}\overline{D^r_{j\ell}}
-
 C^j_{rk}\overline{D^i_{r\ell}}
+
 C^j_{ri}\overline{D^k_{r\ell}}
-
 D^\ell_{ri}\overline{D^k_{jr}}
+
 D^\ell_{rk}\overline{D^i_{jr}}
\right)
=0,
\end{aligned}
\right.
\end{equation}
for any \(1\le i,j,k,\ell\le n\).

When \(\widetilde G\) admits a compact quotient, its Lie algebra \(\mathfrak g\) is unimodular, namely
\(\operatorname{tr}(\operatorname{ad}_x)=0\), \(x\in\mathfrak g\).
In terms of the structure constants, unimodularity is equivalent to
\begin{equation}\label{eq:unimodular}
\sum_{s=1}^n
\left(
C^s_{si}+D^s_{si}
\right)
=0,
\qquad
1\le i\le n.
\end{equation}

We extend each \(e_i\) to a left-invariant vector field on \(\widetilde G\), still denoted by \(e_i\). Since both \(J\) and \(g\) are left-invariant, \(e\) becomes a global unitary frame on \(\widetilde G\) as a Hermitian manifold. This will be our frame of choice from now on. With respect to this frame, the Chern connection \(\nabla^c\) has the expression
\begin{equation}\label{eq:chern-connection}
\nabla^c e_i
=
\sum_{j=1}^n \theta_i^{\ j}e_j
=
\sum_{j,k=1}^n
\left(
D^j_{ik}\varphi^k
-
\overline{D^i_{jk}}\bar\varphi^k
\right)e_j.
\end{equation}
In components,
\(
\nabla^c_{e_k}e_i
=
\sum_{j=1}^nD^j_{ik}e_j,
\)
\(
\nabla^c_{\bar e_k}e_i
=
-\sum_{j=1}^n\overline{D^i_{jk}}e_j
\).

Writing
\(T^{c}(e_i,e_k)=\sum_{j=1}^nT^j_{ik}e_j\)
for the Chern torsion components, we have
\(T^j_{ik} = -C^j_{ik}-D^j_{ik}+D^j_{ki}\).
The following curvature formula will be used repeatedly.

\begin{lemma}[{\cite[Lemma 3]{LiZheng2025}}]\label{lem:chern-curvature}
With respect to any unitary basis \(e\) of \(\mathfrak g^{1,0}\), the Chern curvature components are
\[
R^{c}_{i\bar j k\bar\ell}
=
\sum_{s=1}^n
\left(
D^s_{ki}\overline{D^s_{\ell j}}
-
D^\ell_{si}\overline{D^k_{sj}}
-
D^j_{si}\overline{D^k_{\ell s}}
-
\overline{D^i_{sj}}D^\ell_{ks}
\right).
\]
In particular,
\[
R^{c}_{i\bar i i\bar i}
=
\sum_{s=1}^n
\left(
|D^s_{ii}|^2
-
|D^i_{si}|^2
-
2\operatorname{Re}
\left(
D^i_{si}\overline{D^i_{is}}
\right)
\right).
\]
\end{lemma}

By the definition of \(\widehat R^c\) and
Lemma~\ref{lem:chern-curvature}, we have the following formula.

\begin{lemma}[{\cite[Lemma 4]{LiZheng2025}}]\label{lem:sym-curvature}
With respect to any unitary basis \(e\) of \(\mathfrak g^{1,0}\), we have
\[
\begin{aligned}
4\widehat R^{c}_{i\bar i k\bar k}
={}&
\sum_{s=1}^n
\Bigl(
|D^s_{ki}+D^s_{ik}|^2-|D^k_{si}|^2-|D^i_{sk}|^2
\\
&\quad
-2\operatorname{Re}\Bigl\{
D^k_{sk}\overline{D^i_{si}}
+D^i_{si}\overline{D^k_{ks}}
+D^k_{sk}\overline{D^i_{is}}
\\
&\hspace{8.6em}
+D^i_{sk}\overline{D^i_{ks}}
+D^k_{si}\overline{D^k_{is}}
\Bigr\}
\Bigr),
\end{aligned}
\]
for any \(1\le i,k\le n\).
\end{lemma}

We now write the Bismut connection formulas that will be used below.
Denote
\(\nabla^B e_i=\sum_j(\theta^B)_i^{\ j}e_j\).

\begin{lemma}[{\cite[Section~2]{ChenZheng2025}}]
\label{lem:connection-formulas}
Under a left-invariant unitary frame, the Chern and Bismut
connection matrices satisfy
\((\theta^B)_i^{\ j} = \theta_i^{\ j} +\sum_k \left( T^j_{ik}\varphi^k -\overline{T^i_{jk}}\,\bar\varphi^k \right)\).
In particular,
\begin{equation}\label{eq:connection-coefficients}
\nabla^B_{e_i}e_j=\sum_k(C^k_{ij}+D^k_{ij})e_k,
\qquad
\nabla^B_{\bar e_i}e_j=-\sum_k\overline{C^j_{ik}+D^j_{ik}}\,e_k.
\end{equation}
For left-invariant $U,V,W\in\fg^{1,0}$, these formulas give
\begin{align}
\label{eq:connection}
g(\nabla^B_UV,\bar W)
&=g([U,V],\bar W)+g([\bar W,V],U),\\
\text{and}\qquad\label{eq:metric-connection}
g(\nabla^B_{\bar U}V,\bar W)
&=-g(V,\overline{\nabla^B_UW}).
\end{align}

The Bismut curvature components are
\begin{equation}\label{eq:curvature-coefficients}
\begin{aligned}
R^B_{i\bar j k\bar\ell}
=\sum_s\Bigl[&
(C^s_{ik}+D^s_{ik})\overline{C^s_{j\ell}+D^s_{j\ell}}
-(C^\ell_{is}+D^\ell_{is})\overline{C^k_{js}+D^k_{js}}\\
&-\overline{D^i_{sj}}(C^\ell_{sk}+D^\ell_{sk})
-D^j_{si}\overline{C^k_{s\ell}+D^k_{s\ell}}\Bigr].
\end{aligned}
\end{equation}
Their symmetrization satisfies
\begin{equation}\label{eq:bismut-sym-curvature}
4\widehat R^B_{i\bar i k\bar k}
=4\widehat R^c_{i\bar i k\bar k}
-\sum_s\left(
|T^k_{is}|^2+|T^i_{ks}|^2
+2\operatorname{Re}\bigl(T^i_{is}\overline{T^k_{ks}}\bigr)
\right),
\end{equation}
where $T^j_{ik}=-C^j_{ik}-D^j_{ik}+D^j_{ki}$ are the
Chern torsion coefficients.
\end{lemma}

For every nonzero real vector $x$, we also have
\begin{equation}\label{eq:real-H}
H^B(x-iJx)
=
\frac{g(R^B(x,Jx)Jx,x)}{|x|^4}.
\end{equation}

\section{Compact Lie algebras and left-invariant complex structures}

We keep the notation of Theorems~\ref{thm:main}
and~\ref{thm:bismut}. Since
\(\mathfrak g=\operatorname{Lie}(\widetilde G)\) is compact,
choose a connected compact Lie group \(G\) with Lie algebra
\(\mathfrak g\). As \(\widetilde G\) is simply connected,
it is the universal covering group of \(G\).
The left-invariant complex structure \(J\) descends to a
left-invariant complex structure on \(G\).
We can therefore apply the following result of Ni and Wallach.

\begin{lemma}[{\cite[Section~2]{NiWallach}}]
\label{lem:g10-solvable}
\label{lem:J-invariant-cartan}
There exists a \(J\)-invariant Cartan subalgebra
\(\mathfrak h\subset\mathfrak g\).
Moreover, the complex Lie algebra \(\mathfrak g^{1,0}\) is solvable.
\end{lemma}

Since \(\mathfrak g^{1,0}\) is solvable, choose a Borel subalgebra
\(\mathfrak b\subset\mathfrak g_{\mathbb C}\) containing it.
Let \(\overline{\mathfrak b}\) denote its conjugate with respect
to \(\mathfrak g\).
Following Ni--Wallach's construction, we take the \(J\)-invariant Cartan subalgebra
in Lemma~\ref{lem:J-invariant-cartan} to be
\(\mathfrak h=\mathfrak b\cap\mathfrak g\), \(\mathfrak h_{\mathbb C} = \mathfrak b\cap\overline{\mathfrak b}\).
Let \(\Phi\) be the corresponding root system, and choose the
positive system \(\Phi^+\) determined by \(\mathfrak b\).
Then
\[
\mathfrak g_{\mathbb C}
=\mathfrak h_{\mathbb C}
 \oplus\bigoplus_{\alpha\in\Phi}\mathfrak g_\alpha,
\qquad
\mathfrak b
=\mathfrak h_{\mathbb C}
 \oplus\bigoplus_{\alpha\in\Phi^+}\mathfrak g_\alpha,
\]
where \(\mathfrak g_\alpha\) is the root space corresponding
to \(\alpha\).

Since \(\mathfrak g\) is compact, complex conjugation satisfies
\(\overline{\mathfrak g_\alpha} = \mathfrak g_{-\alpha}\), \(\alpha\in\Phi\).
Hence \(\overline{\mathfrak b}
=\mathfrak h_{\mathbb C}
\oplus\bigoplus_{\alpha\in\Phi^-}\mathfrak g_\alpha\),
where \(\Phi^-:=-\Phi^+\).
Moreover, \(\mathfrak g^{1,0}\subset\mathfrak b\) implies
\(\mathfrak g^{0,1}\subset\overline{\mathfrak b}\).

Set
\(\mathfrak h^{1,0} := \mathfrak h_{\mathbb C}\cap\mathfrak g^{1,0}\), \(\mathfrak h^{0,1} := \mathfrak h_{\mathbb C}\cap\mathfrak g^{0,1}\).
Then
\(\mathfrak h_{\mathbb C} = \mathfrak h^{1,0}\oplus\mathfrak h^{0,1}\), \(\mathfrak h^{0,1} = \overline{\mathfrak h^{1,0}}\).

\begin{lemma}
\label{dec}
\label{lem:positive-roots}
With the above notation,
\[
\mathfrak g^{1,0}
=\mathfrak h^{1,0}
 \oplus\bigoplus_{\alpha\in\Phi^+}\mathfrak g_\alpha,
\qquad
\mathfrak g^{0,1}
=\mathfrak h^{0,1}
 \oplus\bigoplus_{\alpha\in\Phi^-}\mathfrak g_\alpha.
\]
\end{lemma}

\begin{proof}
The root-space decompositions of \(\mathfrak g_{\mathbb C}\)
and \(\mathfrak b\), together with
\(\overline{\mathfrak g_\alpha}=\mathfrak g_{-\alpha}\), give
\[
\begin{aligned}
\dim_{\mathbb C}\mathfrak b
&=
\frac12\left(
\dim_{\mathbb C}\mathfrak g_{\mathbb C}
+
\dim_{\mathbb C}\mathfrak h_{\mathbb C}
\right)
\\
&=
\dim_{\mathbb C}\mathfrak g^{1,0}
+
\dim_{\mathbb C}\mathfrak h^{0,1}.
\end{aligned}
\]
Since \(\mathfrak g^{1,0}\) and \(\mathfrak h^{0,1}\) are
contained in \(\mathfrak b\) and have trivial intersection,
we obtain
\(\mathfrak b = \mathfrak g^{1,0}\oplus\mathfrak h^{0,1}\).

Fix \(\alpha\in\Phi^+\).
The restriction of \(\alpha\) to \(\mathfrak h^{1,0}\) is nonzero.
Indeed, the compact conjugation identity
\(\alpha(\overline H)=-\overline{\alpha(H)}\)
shows that vanishing on \(\mathfrak h^{1,0}\) would force
\(\alpha\) to vanish on \(\mathfrak h^{0,1}\), hence on all
of \(\mathfrak h_{\mathbb C}\), contradicting \(\alpha\ne0\).

Choose \(H\in\mathfrak h^{1,0}\) with \(\alpha(H)\ne0\).
Since \(\mathfrak h_{\mathbb C}\) is abelian and
\(\mathfrak g^{1,0}\) is a Lie subalgebra, every
\(X\in\mathfrak g_\alpha\) satisfies
\[
\alpha(H)X
=
[H,X]
\in
[H,\mathfrak b]
=
[H,\mathfrak g^{1,0}]
\subset
\mathfrak g^{1,0}.
\]
Thus \(\mathfrak g_\alpha\subset\mathfrak g^{1,0}\)
for every \(\alpha\in\Phi^+\).
Intersecting the root-space decomposition of \(\mathfrak b\)
with \(\mathfrak g^{1,0}\) now gives
\(\mathfrak g^{1,0} = \mathfrak h^{1,0} \oplus \bigoplus_{\alpha\in\Phi^+}\mathfrak g_\alpha\).
The second decomposition follows by conjugation.
\end{proof}

We fix this Cartan subalgebra and positive root system from now on,
and use the resulting decompositions in the curvature computations
below.
\section{Proof of Theorem~\ref{thm:main}}

We begin with a consequence of the theorem of Wang and Zheng.

\begin{lemma}\label{lem:chern-constant}
Let $(M^n,J,g)$ be a compact Hermitian manifold with $c_1(M)_{\R}=0$.
If $H^c\equiv c$, then $c=0$.
\end{lemma}

\begin{proof}
Suppose that $c\ne0$. By Wang and Zheng
\cite[Main Theorem]{WangZhengNonzero2026}, $g$ is K\"ahler.
Hence $R^c=\widehat R^c$. In a local unitary frame, taking the trace
in \eqref{eq:polarization} gives
\[
 \sum_{k=1}^n R^c_{i\bar j k\bar k}
 =\frac{n+1}{2}\,c\,\delta_{ij}.
\]
Thus the Ricci form $\rho$ of $g$ satisfies
$\rho=\frac{n+1}{2}c\,\omega$, where $\omega$ is the K\"ahler form.
Since $[\rho]=2\pi c_1(M)_{\R}=0$ and $d\omega=0$, Stokes' theorem gives
\[
 0=\int_M\rho\wedge\omega^{n-1}
   =\frac{n+1}{2}\,c\int_M\omega^n.
\]
Since $\int_M\omega^n>0$, this contradicts $c\ne0$.
\end{proof}

Let $M=\Gamma\backslash\widetilde G$ be a Lie-Hermitian manifold.
A left-invariant $(1,0)$-frame on $\widetilde G$ descends to a global
smooth frame of $T^{1,0}M$. Thus $T^{1,0}M$ is trivial as a smooth
complex vector bundle, so $c_1(M)=0$.
If $H^c\equiv c$, Lemma~\ref{lem:chern-constant} gives $c=0$.

We now consider the case \(H^c\equiv0\) with compact Lie algebra
\(\fg\). By Lemma~\ref{dec},
\(\mathfrak g^{1,0}=\mathfrak h^{1,0}
\oplus\bigoplus_{\alpha\in\Phi^+}\mathfrak g_\alpha\),
where \(\mathfrak h^{1,0}
=\mathfrak h_{\mathbb C}\cap\mathfrak g^{1,0}\).

\begin{lemma}\label{lem:D1-vanishing}
Assume \(H^c\equiv0\).
Let \(\{e_1,\ldots,e_n\}\) be a left-invariant unitary frame
with \(e_1\in\mathfrak h^{1,0}\). Then \(D^j_{1k}=0\) for all \(j,k\).
\end{lemma}

\begin{proof}
By Lemma~\ref{dec},
\([\bar e_1,e_k]\in\mathfrak g^{1,0}\).
Since \(g(\mathfrak g^{1,0},\mathfrak g^{1,0})=0\),
the definition of the structure constants gives
\(D^1_{ik} = \left\langle[\bar e_1,e_k],e_i\right\rangle = 0\)
for all \(i,k\).

By \eqref{eq:polarization}, \(H^c\equiv0\) gives \(\widehat R^c=0\).
We apply Lemma~\ref{lem:sym-curvature} with \(k=1\) and sum over \(i\).
Since \(D^1_{ik}=0\), we get
\[
\begin{aligned}
0 &= 2(n+1)c = 4\sum_{i=1}^n \widehat R^c_{i\bar i1\bar1}\\
  &= \sum_{i,s=1}^n \Bigl(
      |D^s_{1i}+D^s_{i1}|^2 - |D^i_{s1}|^2
      - 2\operatorname{Re}\bigl(D^i_{s1}\overline{D^i_{1s}}\bigr)
     \Bigr) = \sum_{i,s=1}^n |D^s_{1i}|^2.
\end{aligned}
\]
For the last equality, expand the square and interchange \(i\) and \(s\).
Thus \(D^s_{1i}=0\) for all \(s,i\).
\end{proof}

\begin{theorem}\label{thm:abelian-flat}
Assume \(H^c\equiv0\). Then \(\mathfrak g\) is abelian.
Consequently, \(M\) is a complex torus and \(g\) is Chern flat.
\end{theorem}

\begin{proof}
Suppose that \(\mathfrak g\) is not abelian.
Then \(\Phi\ne\varnothing\), so we may choose
\(\alpha\in\Phi^+\) and
\(0\ne E_\alpha\in\mathfrak g_\alpha\subset\mathfrak g^{1,0}\).
The root-space relations for compact Lie algebras give
\(0\ne[\bar E_\alpha,E_\alpha]\in\mathfrak h_{\mathbb C}\).
Moreover,
\(\overline{[\bar E_\alpha,E_\alpha]} = [E_\alpha,\bar E_\alpha] = -[\bar E_\alpha,E_\alpha]\).
Thus \([\bar E_\alpha,E_\alpha]=\sqrt{-1}Y_\alpha\)
for some \(0\ne Y_\alpha\in\mathfrak h\).

Set \(X=Y_\alpha-\sqrt{-1}JY_\alpha\in\mathfrak h^{1,0}\).
Take a left-invariant unitary frame with \(e_1=X/|X|\).
By Lemma~\ref{lem:D1-vanishing},
\(\left\langle[\bar e_j,e_k],X\right\rangle = |X|D^j_{1k} = 0\)
for all \(j,k\). Hence
\[
\begin{aligned}
0
&=
\left\langle[\bar E_\alpha,E_\alpha],X\right\rangle
\\
&=
\left\langle
\sqrt{-1}Y_\alpha,\,
Y_\alpha-\sqrt{-1}JY_\alpha
\right\rangle
=
\sqrt{-1}|Y_\alpha|^2,
\end{aligned}
\]
contradicting \(Y_\alpha\ne0\).

Hence \(\mathfrak g\) is abelian.
All structure constants vanish, so \(g\) is Chern flat.
Since \(\widetilde G\) is simply connected and abelian and
\(M\) is compact,
\(M=\Gamma\backslash\widetilde G\) is a complex torus.
\end{proof}

\begin{proof}[Proof of Theorem~\ref{thm:main}]
Since $c_1(M)=0$, Lemma~\ref{lem:chern-constant} gives $c=0$.
Theorem~\ref{thm:abelian-flat} gives the conclusion.
\end{proof}

We also rule out strictly negative Chern holomorphic sectional
curvature for arbitrary Hermitian metrics on compact quotients
with left-invariant complex structures.

\begin{proposition}\label{prop:no-negative-chern}
Let $M=\Gamma\backslash\widetilde G$ be a compact quotient of a connected
Lie group by a discrete subgroup, with $\dim_{\mathbb C}M=n$.
Suppose that $J$ is induced by a left-invariant complex structure on
$\widetilde G$. Then $(M,J)$ admits no Hermitian metric with everywhere
strictly negative Chern holomorphic sectional curvature.
\end{proposition}

\begin{proof}
Suppose that such a metric exists. Since $M$ is compact,
$H^c\leq-\varepsilon$ for some $\varepsilon>0$. The same bound holds
on $\widetilde G$. By \cite[Theorem~3.8]{Kobayashi1967},
$(\widetilde G,J)$ is Kobayashi hyperbolic.
Left translations are biholomorphisms and act transitively on
$\widetilde G$. By Nakajima's theorem \cite{Nakajima1985},
$(\widetilde G,J)$ is biholomorphic to a bounded homogeneous domain $D$.

The Bergman metric of $D$ is K\"ahler--Einstein with negative
Einstein constant \cite[p.~185]{PanWangZhang2016}. We normalize
the metric so that this constant is $-1$.
Every biholomorphism of $D$ preserves this metric,
so it descends to a K\"ahler metric $b$ on $M$.
Its Ricci form $\rho_b$ and K\"ahler form $\omega_b$ satisfy
\[
 \rho_b=-\omega_b.
\]

Since $J$ is left-invariant, the same frame argument gives
$c_1(M)=0$. Thus $[\rho_b]=2\pi c_1(M)_{\R}=0$.
Since $d\omega_b=0$, Stokes' theorem gives
\[
0=\int_M\rho_b\wedge\omega_b^{n-1}
 =-\int_M\omega_b^n<0,
\]
a contradiction.
\end{proof}

% ------------------------------------------------------------

\section{Proof of Theorem~\ref{thm:bismut}}

Throughout this section, $(M=\Gamma\backslash\widetilde G,J,g)$
is a Lie-Hermitian manifold with compact Lie algebra
$\fg=\operatorname{Lie}(\widetilde G)$.
Fix a positive-definite
$\operatorname{ad}$-invariant real inner product $g_0$ on $\fg$,
and extend it complex bilinearly to $\fg_{\mathbb C}$.
Its invariance means that
\(g_0([u,v],w)=g_0(u,[v,w]) \) \((u,v,w\in\fg_{\mathbb C})\).

\begin{lemma}\label{lem:nonnegative}
If $H^B\equiv c$, then $c=0$.
\end{lemma}

\begin{proof}
Let $P$ be the positive-definite, $g_0$-self-adjoint endomorphism
determined by
\(g(u,v)=g_0(Pu,v)\).
We use the largest and smallest eigenvalues of $P$ to show that
$c\ge0$ and $c\le0$, respectively.

Let $0\ne x\in\fg$ satisfy $Px=\lambda x$.
All vectors below are regarded as left-invariant vector fields.
By \eqref{eq:connection} and \eqref{eq:metric-connection},
for every $u\in\fg$ we have
\[
g(\nabla_x^B x,u)
=-g([x,u],x)
=-\lambda g_0([x,u],x)=0.
\]

Thus $\nabla_x^B x=0$. Since $\nabla^B J=0$,
\(\nabla_x^B Jx=J\nabla_x^B x=0\).

By $\nabla^B g=0$ and left invariance,
\[
g(\nabla_x^B\nabla_{Jx}^B Jx,x)
=-g(\nabla_{Jx}^B Jx,\nabla_x^B x)=0.
\]
Also, since $\nabla^B g=0$ and $g(Jx,x)=0$,
\[
\begin{aligned}
0
&=[x,Jx]\bigl(g(Jx,x)\bigr)\\
&=g(\nabla^B_{[x,Jx]}Jx,x)
 +g(Jx,\nabla^B_{[x,Jx]}x).
\end{aligned}
\]
Thus,
\begin{equation}\label{eq:curvature-eigenvector}
\begin{aligned}
&g(R^B(x,Jx)Jx,x)\\
&\quad=g(\nabla_x^B\nabla_{Jx}^B Jx,x)
 -g(\nabla_{Jx}^B\nabla_x^B Jx,x)\\
&\qquad-g(\nabla^B_{[x,Jx]}Jx,x)\\
&\quad=-g(\nabla^B_{[x,Jx]}Jx,x)
 =g(\nabla^B_{[x,Jx]}x,Jx).
\end{aligned}
\end{equation}

Since $g(T^B(\cdot,\cdot),\cdot)$ is a $3$-form,
\(g(T^B(x,Jx),u)=g(T^B(Jx,u),x)\).
Using $\nabla_x^B Jx=0$ and $\nabla^B g=0$, we have
\[
\begin{aligned}
g(T^B(x,Jx),u)
&=-g(\nabla_{Jx}^B x,u)-g([x,Jx],u),\\
g(T^B(Jx,u),x)
&=-g(\nabla_{Jx}^B x,u)
  +g(\nabla_u^B x,Jx)-g([Jx,u],x).
\end{aligned}
\]
Hence,
\(g(\nabla_u^B x,Jx) =g([Jx,u],x)-g([x,Jx],u)\).
By $Px=\lambda x$ and the invariance of $g_0$,
\(g([Jx,u],x) =\lambda g_0([Jx,u],x) =\lambda g_0([x,Jx],u)\).
Therefore,
\(g(\nabla_u^B x,Jx) =g_0\bigl((\lambda I-P)[x,Jx],u\bigr)\).
Taking $u=[x,Jx]$ and combining \eqref{eq:curvature-eigenvector}
with \eqref{eq:real-H}, we obtain
\[
c\,|x|^4
=g(R^B(x,Jx)Jx,x)
=g_0\bigl((\lambda I-P)[x,Jx],[x,Jx]\bigr).
\]

If $\lambda$ is the largest eigenvalue of $P$, then
$\lambda I-P$ is positive semidefinite, so $c\ge0$.
If $\lambda$ is the smallest eigenvalue of $P$, then
$\lambda I-P$ is negative semidefinite, so $c\le0$.
Hence $c=0$.
\end{proof}

By Lemma~\ref{lem:nonnegative}, it remains to show that
$H^B\equiv0$ implies $R^B=0$.
For the remainder of the proof of Theorem~\ref{thm:bismut},
we assume $H^B\equiv0$. By \eqref{eq:polarization}, we have
\begin{equation}\label{eq:c-zero}
 H^B\equiv0,\qquad \widehat R^B=0.
\end{equation}
Fix the $J$-invariant Cartan subalgebra $\fh$ and the positive
roots $\Phi^+$ as in Lemma~\ref{dec}.
We next show that every vector in $\fh_{\mathbb C}$ is
parallel with respect to $\nabla^B$.
The trace identity below holds for every Hermitian inner product
on $(\fg,J)$.

\begin{lemma}\label{lem:trace}
For any Hermitian inner product $g$ and any unitary basis
$e_1,\ldots,e_n$ with $e_1\in\fh^{1,0}$, one has
\begin{equation}\label{eq:trace}
 4\sum_i\widehat R^B_{i\bar i1\bar1}
 =-\sum_{i,k}|C^1_{ik}|^2
  -\sum_{i,k}|D^k_{i1}-C^k_{1i}|^2.
\end{equation}
\end{lemma}

\begin{proof}
As in the proof of Lemma~\ref{lem:D1-vanishing},
the condition $e_1\in\fh^{1,0}$ implies
$D^1_{ik}=0$ for all $i,k$.
Using Lemma~\ref{lem:sym-curvature} together with
\eqref{eq:unimodular} and \eqref{eq:bismut-sym-curvature},
we obtain
\[
 \begin{aligned}
 4\sum_i\widehat R^B_{i\bar i1\bar1}
 ={}&-\sum_{i,k}|C^1_{ik}|^2
     -\sum_{i,k}|D^k_{i1}-C^k_{1i}|^2\\
 &+2\operatorname{Re}\sum_{i,k}
   (D^k_{i1}-C^k_{1i})\overline{D^k_{1i}}\\
 &+2\operatorname{Re}\sum_{i,s}
   C^1_{1s}\overline{D^i_{si}}.
 \end{aligned}
\]
The third identity in \eqref{eq:jacobi-CD}, with $i=j=1$
and $\ell=k$, summed over $k$, gives
\begin{equation}\label{eq:jacobi}
 \sum_{i,k}(D^k_{i1}-C^k_{1i})\overline{D^k_{1i}}
 =-\sum_{i,s}C^1_{1s}\overline{D^i_{si}}.
\end{equation}
Hence \eqref{eq:trace} follows.
\end{proof}

Since $\widehat R^B=0$, Lemma~\ref{lem:trace} implies
\(C^1_{ik}=0\), \(D^k_{i1}=C^k_{1i}\).
Together with $D^1_{ik}=0$, the connection formulas
\eqref{eq:connection-coefficients} give
\(\nabla^B_{e_i}e_1=0\), \(\nabla^B_{\bar e_i}e_1=0\).
As $e_1$ is an arbitrary unit vector in $\fh^{1,0}$,
complex linearity and conjugation yield
\begin{equation}\label{eq:Cartan-first}
 \nabla^B_UH=0
 \qquad
 (U\in\fg_{\mathbb C},\ H\in\fh_{\mathbb C}).
\end{equation}

For $H\in\fh$ and $U\in\fg$, \eqref{eq:Cartan-first} gives
\([H,U]=\nabla^B_HU-T^B(H,U)\).
Since $g(T^B(\cdot,\cdot),\cdot)$ is alternating,
\(g(T^B(H,U),V)+g(U,T^B(H,V))=0\).
Thus, by $\nabla^Bg=0$ and left invariance,
\begin{equation}\label{eq:Cartan-invariance}
 \begin{aligned}
 g([H,U],V)+g(U,[H,V])
 ={}&g(\nabla^B_HU,V)+g(U,\nabla^B_HV)\\
 &-g(T^B(H,U),V)-g(U,T^B(H,V))\\
 ={}&H\bigl(g(U,V)\bigr)=0.
 \end{aligned}
\end{equation}
Therefore $g$ is $\ad_{\fh}$-invariant.

For $U\in\fg_\alpha$, $V\in\fg_\beta$, and $H\in\fh$,
\eqref{eq:Cartan-invariance} gives
\[
 \begin{aligned}
 0
 &=g([H,U],\bar V)+g(U,[H,\bar V])\\
 &=(\alpha(H)-\beta(H))g(U,\bar V).
 \end{aligned}
\]
If $\alpha\ne\beta$, we can choose $H$ with
$\alpha(H)\ne\beta(H)$, so $g(U,\bar V)=0$.
The same argument with $U\in\fh^{1,0}$ gives
\begin{equation}\label{eq:orthogonality}
 \begin{aligned}
 g(\fh^{1,0},\overline{\fg_\alpha})&=0
 &&(\alpha\in\Phi^+),\\
 g(\fg_\alpha,\overline{\fg_\beta})&=0
 &&(\alpha,\beta\in\Phi^+,\ \alpha\ne\beta).
 \end{aligned}
\end{equation}

Choose $E_\alpha\in\fg_\alpha$ with
$g_0(E_\alpha,\bar E_\alpha)=1$, and put
\(\lambda_\alpha=g(E_\alpha,\bar E_\alpha)>0\), \(H_\alpha=[\bar E_\alpha,E_\alpha]\in i\fh\).
The invariance of $g_0$ gives
\begin{equation}\label{eq:root-dual}
 g_0(H_\alpha,H)
 =g_0(\bar E_\alpha,[E_\alpha,H])
 =-\alpha(H)
 \qquad(H\in\fh_{\mathbb C}).
\end{equation}
In particular,
\(H_{\alpha+\beta}=H_\alpha+H_\beta \) whenever \(\alpha+\beta\in\Phi^+\).

We next show that the connection vanishes in every root direction.

\begin{lemma}\label{lem:root-derivatives}
For every $\alpha\in\Phi^+$ and $U\in\fg_{\mathbb C}$,
\begin{equation}\label{eq:root-derivatives-zero}
 \nabla^B_{E_\alpha}U
 =\nabla^B_{\bar E_\alpha}U=0.
\end{equation}
\end{lemma}

\begin{proof}
By \eqref{eq:Cartan-first} and $\nabla^Bg=0$, for
$U\in\fg_{\mathbb C}$ and $K\in\fh_{\mathbb C}$,
\[
 g(\nabla^B_UE_\alpha,K)
 =U\bigl(g(E_\alpha,K)\bigr)
  -g(E_\alpha,\nabla^B_UK)
 =0.
\]
By \eqref{eq:orthogonality}, $\nabla^B_UE_\alpha$ has no Cartan component.
Since $\nabla^B$ preserves type, it lies in the sum of the
positive root spaces.

Let $H\in\fh^{1,0}$. By \eqref{eq:connection},
\[
 \begin{aligned}
 g(\nabla^B_HE_\alpha,\bar E_\beta)
 &=g([H,E_\alpha],\bar E_\beta)
   +g([\bar E_\beta,E_\alpha],H)\\
 &=\alpha(H)g(E_\alpha,\bar E_\beta)
   +g([\bar E_\beta,E_\alpha],H).
 \end{aligned}
\]
If $\beta\ne\alpha$, both terms vanish by
\eqref{eq:orthogonality}, since $[\bar E_\beta,E_\alpha]$
is either zero or a root vector.
If $\beta=\alpha$, this bracket is $H_\alpha$, and hence
\(g(\nabla^B_HE_\alpha,\bar E_\alpha) =\lambda_\alpha\alpha(H)+g(H,H_\alpha)\).
Therefore
\(
 \nabla^B_HE_\alpha
 =\left(
   \alpha(H)+\frac{g(H,H_\alpha)}{\lambda_\alpha}
  \right)E_\alpha
\)
for $H\in\fh^{1,0}$.

For $\bar H\in\fh^{0,1}$, \eqref{eq:metric-connection} gives
\(g(\nabla^B_{\bar H}E_\alpha,\bar E_\beta) =-g(E_\alpha,\overline{\nabla^B_HE_\beta})\),
which vanishes when $\beta\ne\alpha$.
For $\beta=\alpha$, using
$\alpha(\bar H)=-\overline{\alpha(H)}$ and
$\overline{H_\alpha}=-H_\alpha$, we obtain
\[
 \begin{aligned}
 g(\nabla^B_{\bar H}E_\alpha,\bar E_\alpha)
 &=-\overline{\lambda_\alpha\alpha(H)+g(H,H_\alpha)}\\
 &=\lambda_\alpha\alpha(\bar H)+g(\bar H,H_\alpha).
 \end{aligned}
\]
Thus, by complex linearity,
\begin{equation}\label{eq:Cartan-root}
 \nabla^B_HE_\alpha
 =\left(
   \alpha(H)+\frac{g(H,H_\alpha)}{\lambda_\alpha}
  \right)E_\alpha
 \qquad(H\in\fh_{\mathbb C}).
\end{equation}

For positive roots $\alpha,\beta,\delta$,
\eqref{eq:connection} gives
\[
 g(\nabla^B_{E_\alpha}E_\beta,\bar E_\delta)
 =g([E_\alpha,E_\beta],\bar E_\delta)
  +g([\bar E_\delta,E_\beta],E_\alpha).
\]
By \eqref{eq:orthogonality}, either term can be nonzero only
when $\delta=\alpha+\beta$. Since there is no Cartan component,
\begin{equation}\label{eq:root-connection-zero}
 \nabla^B_{E_\alpha}E_\beta=0
 \qquad\text{if }\alpha+\beta\notin\Phi.
\end{equation}

Suppose that $\gamma=\alpha+\beta\in\Phi^+$, and write
\([E_\alpha,E_\beta]=N_{\alpha\beta}E_\gamma\), \(N_{\alpha\beta}\ne0\).
The bracket $[\bar E_\gamma,E_\beta]$ belongs to
$\fg_{-\alpha}$. By the invariance of $g_0$,
\[
g_0([\bar E_\gamma,E_\beta],E_\alpha)
=g_0(\bar E_\gamma,[E_\beta,E_\alpha])
=-N_{\alpha\beta}.
\]
Hence
\([\bar E_\gamma,E_\beta] =-N_{\alpha\beta}\bar E_\alpha\).
Substituting into \eqref{eq:connection}, we obtain
\[
\begin{aligned}
g(\nabla^B_{E_\alpha}E_\beta,\bar E_\gamma)
&=g([E_\alpha,E_\beta],\bar E_\gamma)
  +g([\bar E_\gamma,E_\beta],E_\alpha)\\
&=N_{\alpha\beta}\lambda_\gamma-N_{\alpha\beta}\lambda_\alpha
  =(\lambda_\gamma-\lambda_\alpha)N_{\alpha\beta}.
\end{aligned}
\]
Therefore
\begin{equation}\label{eq:root-connection}
 \nabla^B_{E_\alpha}E_\beta
 =\frac{\lambda_\gamma-\lambda_\alpha}{\lambda_\gamma}
  N_{\alpha\beta}E_\gamma.
\end{equation}

By \eqref{eq:metric-connection} and \eqref{eq:root-connection},
\[
g(\nabla^B_{\bar E_\alpha}E_\gamma,\bar E_\beta)
=-g(E_\gamma,\overline{\nabla^B_{E_\alpha}E_\beta})
=-(\lambda_\gamma-\lambda_\alpha)\overline{N_{\alpha\beta}}.
\]
For $\delta\ne\beta$, the same identity gives
\(g(\nabla^B_{\bar E_\alpha}E_\gamma,\bar E_\delta) =-g(E_\gamma,\overline{\nabla^B_{E_\alpha}E_\delta}) =0\),
because $\nabla^B_{E_\alpha}E_\delta$ lies in
$\fg_{\alpha+\delta}$, when this root space exists.
Consequently,
\begin{equation}\label{eq:conjugate-root-connection}
 \nabla^B_{\bar E_\alpha}E_\gamma
 =-\frac{\lambda_\gamma-\lambda_\alpha}{\lambda_\beta}
   \overline{N_{\alpha\beta}}E_\beta.
\end{equation}

For $H\in\fh^{1,0}$, we have
$[H,\bar E_\alpha]=-\alpha(H)\bar E_\alpha$.
Using \eqref{eq:Cartan-root} and \eqref{eq:conjugate-root-connection},
we obtain
\begin{equation}\label{eq:mixed-root-curvature}
 \begin{aligned}
 &R^B(H,\bar E_\alpha,E_\gamma,\bar E_\beta)\\
 &\quad=
 g(\nabla^B_H\nabla^B_{\bar E_\alpha}E_\gamma,\bar E_\beta)
 -g(\nabla^B_{\bar E_\alpha}\nabla^B_HE_\gamma,\bar E_\beta)\\
 &\qquad
 +\alpha(H)g(\nabla^B_{\bar E_\alpha}E_\gamma,\bar E_\beta)\\
 &\quad=
 -(\lambda_\gamma-\lambda_\alpha)
  \overline{N_{\alpha\beta}}\times
 \left(
  (\alpha+\beta-\gamma)(H)
  +\frac{g(H,H_\beta)}{\lambda_\beta}
  -\frac{g(H,H_\gamma)}{\lambda_\gamma}
 \right)\\
 &\quad=
 (\lambda_\gamma-\lambda_\alpha)
 \overline{N_{\alpha\beta}}\,
 g\left(
 H,\frac{H_\gamma}{\lambda_\gamma}
   -\frac{H_\beta}{\lambda_\beta}
 \right).
 \end{aligned}
\end{equation}

By \eqref{eq:Cartan-first}, $R^B(U,V)H=0$.
Hence $\widehat R^B=0$ gives
\[
 \begin{aligned}
 0
 &=4\widehat R^B(H,\bar E_\alpha,E_\gamma,\bar E_\beta)\\
 &=R^B(H,\bar E_\alpha,E_\gamma,\bar E_\beta)
   +R^B(H,\bar E_\beta,E_\gamma,\bar E_\alpha).
 \end{aligned}
\]
Substituting \eqref{eq:mixed-root-curvature} and using
$N_{\beta\alpha}=-N_{\alpha\beta}\ne0$, we obtain
\[
 g\left(
 H,\,
 \frac{\lambda_\alpha-\lambda_\beta}{\lambda_\gamma}H_\gamma
 +\frac{\lambda_\gamma-\lambda_\alpha}{\lambda_\beta}H_\beta
 -\frac{\lambda_\gamma-\lambda_\beta}{\lambda_\alpha}H_\alpha
 \right)=0
 \qquad(H\in\fh^{1,0}).
\]
Since $H_\alpha,H_\beta,H_\gamma\in i\fh$ and all coefficients
are real, conjugation and the nondegeneracy of $g$ on
$\fh_{\mathbb C}$ imply
\begin{equation}\label{eq:root-relation}
 \frac{\lambda_\alpha-\lambda_\beta}{\lambda_\gamma}H_\gamma
 +\frac{\lambda_\gamma-\lambda_\alpha}{\lambda_\beta}H_\beta
 -\frac{\lambda_\gamma-\lambda_\beta}{\lambda_\alpha}H_\alpha
 =0.
\end{equation}

The roots $\alpha,\beta$ are linearly independent, so
\eqref{eq:root-dual} implies that $H_\alpha,H_\beta$ are
linearly independent as well.
Substituting $H_\gamma=H_\alpha+H_\beta$ into
\eqref{eq:root-relation} and comparing coefficients gives
\[
 \begin{aligned}
 (\lambda_\alpha-\lambda_\gamma)
 (\lambda_\alpha+\lambda_\gamma-\lambda_\beta)&=0,\\
 (\lambda_\beta-\lambda_\gamma)
 (\lambda_\beta+\lambda_\gamma-\lambda_\alpha)&=0.
 \end{aligned}
\]
Since all three $\lambda$'s are positive, these identities imply
\begin{equation}\label{eq:triple-equality}
 \lambda_\alpha=\lambda_\beta=\lambda_{\alpha+\beta}
 \qquad\text{whenever }\alpha+\beta\in\Phi^+.
\end{equation}

By \eqref{eq:root-connection-zero},
\eqref{eq:root-connection}, and \eqref{eq:triple-equality},
\(\nabla^B_{E_\alpha}E_\beta=0 \) \((\alpha,\beta\in\Phi^+)\).
Together with \eqref{eq:Cartan-first}, this gives
$\nabla^B_{E_\alpha}V=0$ for every $V\in\fg^{1,0}$.
For $V,W\in\fg^{1,0}$, \eqref{eq:metric-connection} then gives
\(g(\nabla^B_{\bar E_\alpha}V,\bar W) =-g(V,\overline{\nabla^B_{E_\alpha}W})=0\).
Thus $\nabla^B_{\bar E_\alpha}V=0$. Finally,
\(\nabla^B_{E_\alpha}\bar V =\overline{\nabla^B_{\bar E_\alpha}V}=0\), \(\nabla^B_{\bar E_\alpha}\bar V =\overline{\nabla^B_{E_\alpha}V}=0\).
This proves the lemma.
\end{proof}
\begin{lemma}\label{lem:flatness}
If $H^B=0$, then $R^B=0$.
\end{lemma}

\begin{proof}
By \eqref{eq:polarization}, $\widehat R^B=0$.
Let $H,K\in\fh_{\mathbb C}$, $U,V\in\fg_{\mathbb C}$, and
$\alpha,\beta\in\Phi^+$.
By \eqref{eq:Cartan-first},
\(R^B(U,V)H=0\).
By \eqref{eq:Cartan-root},
\[
\begin{aligned}
\nabla^B_H\nabla^B_KE_\alpha
&=
\left(\alpha(K)+\frac{g(K,H_\alpha)}{\lambda_\alpha}\right)
\left(\alpha(H)+\frac{g(H,H_\alpha)}{\lambda_\alpha}\right)
E_\alpha\\
&=\nabla^B_K\nabla^B_HE_\alpha.
\end{aligned}
\]
Since $[H,K]=0$, conjugation and \eqref{eq:Cartan-first} give
\(R^B(H,K)U=0\).

By \eqref{eq:root-derivatives-zero},
\[
\begin{alignedat}{2}
R^B(H,E_\alpha)U
&=-\alpha(H)\nabla^B_{E_\alpha}U=0,
&\quad R^B(H,\bar E_\alpha)U
&=\alpha(H)\nabla^B_{\bar E_\alpha}U=0,\\
R^B(E_\alpha,E_\beta)U
&=-\nabla^B_{[E_\alpha,E_\beta]}U=0,
&\quad R^B(E_\alpha,\bar E_\beta)U
&=-\nabla^B_{[E_\alpha,\bar E_\beta]}U=0
\quad(\alpha\ne\beta).
\end{alignedat}
\]
In the last two equalities, the brackets are either zero or root vectors.

For opposite roots, \eqref{eq:root-derivatives-zero} and
\eqref{eq:Cartan-root} give
\[
\begin{aligned}
R^B(E_\alpha,\bar E_\alpha)E_\beta
&=-\nabla^B_{[E_\alpha,\bar E_\alpha]}E_\beta
  =\nabla^B_{H_\alpha}E_\beta\\
&=\left(
\beta(H_\alpha)+\frac{g(H_\alpha,H_\beta)}{\lambda_\beta}
\right)E_\beta.
\end{aligned}
\]
Thus, by \eqref{eq:orthogonality}, the only remaining components,
up to conjugation and skew-symmetry, are
\begin{equation}\label{eq:remaining-curvature}
\begin{aligned}
R^B(E_\alpha,\bar E_\alpha,E_\beta,\bar E_\beta)
&=g(\nabla^B_{H_\alpha}E_\beta,\bar E_\beta)\\
&=
\left(
\beta(H_\alpha)+\frac{g(H_\alpha,H_\beta)}{\lambda_\beta}
\right)g(E_\beta,\bar E_\beta)\\
&=\lambda_\beta\beta(H_\alpha)+g(H_\alpha,H_\beta).
\end{aligned}
\end{equation}

The diagonal components vanish by $H^B(E_\alpha)=0$.
For $\alpha\ne\beta$, the vanishings above and $\widehat R^B=0$ give
\[
\begin{aligned}
0
&=4\widehat R^B(E_\alpha,\bar E_\alpha,E_\beta,\bar E_\beta)\\
&=R^B(E_\alpha,\bar E_\alpha,E_\beta,\bar E_\beta)
 +R^B(E_\beta,\bar E_\beta,E_\alpha,\bar E_\alpha).
\end{aligned}
\]
By \eqref{eq:root-dual},
\(\beta(H_\alpha) =-g_0(H_\beta,H_\alpha) =\alpha(H_\beta)\).
Using \eqref{eq:remaining-curvature} and these two identities,
we obtain
\begin{equation}\label{eq:curvature-difference}
\begin{aligned}
2R^B(E_\alpha,\bar E_\alpha,E_\beta,\bar E_\beta)
&=R^B(E_\alpha,\bar E_\alpha,E_\beta,\bar E_\beta)\\
&\quad-R^B(E_\beta,\bar E_\beta,E_\alpha,\bar E_\alpha)\\
&=\lambda_\beta\beta(H_\alpha)
  -\lambda_\alpha\alpha(H_\beta)\\
&=(\lambda_\beta-\lambda_\alpha)\beta(H_\alpha).
\end{aligned}
\end{equation}

If $\alpha+\beta\notin\Phi$, then $[E_\alpha,E_\beta]=0$;
otherwise, \eqref{eq:triple-equality} gives $\lambda_\alpha=\lambda_\beta$.
Similarly, $[\bar E_\alpha,E_\beta]=0$ unless $\beta-\alpha\in\Phi$.
In that case, apply \eqref{eq:triple-equality} to
$\beta=\alpha+(\beta-\alpha)$ or $\alpha=\beta+(\alpha-\beta)$,
choosing positive summands, to obtain $\lambda_\alpha=\lambda_\beta$.
The Jacobi identity then gives
\[
\begin{aligned}
(\lambda_\beta-\lambda_\alpha)\beta(H_\alpha)E_\beta
&=(\lambda_\beta-\lambda_\alpha)[H_\alpha,E_\beta]\\
&=(\lambda_\beta-\lambda_\alpha)
[[\bar E_\alpha,E_\alpha],E_\beta]\\
&=[\bar E_\alpha,
   (\lambda_\beta-\lambda_\alpha)[E_\alpha,E_\beta]]\\
&\quad-[E_\alpha,
   (\lambda_\beta-\lambda_\alpha)[\bar E_\alpha,E_\beta]]\\
&=0.
\end{aligned}
\]
Since $E_\beta\ne0$, \eqref{eq:curvature-difference} shows that the
remaining curvature components vanish.
Hence $R^B=0$.
\end{proof}

\begin{proof}[Proof of Theorem~\ref{thm:bismut}]
By Lemma~\ref{lem:nonnegative}, $c=0$.
Lemma~\ref{lem:flatness} then gives $R^B=0$.
\end{proof}

Theorems~\ref{thm:main} and~\ref{thm:bismut} lead us to ask whether,
on Lie-Hermitian manifolds with compact Lie algebra, vanishing
holomorphic sectional curvature also implies flatness for other
Gauduchon connections.

\begin{remark}\label{rem:gauduchon}
The Gauduchon connections are defined by
\[
 \nabla^r=\frac{1+r}{2}\nabla^c+\frac{1-r}{2}\nabla^B,
 \qquad r\in\R.
\]
Thus $\nabla^1=\nabla^c$ and $\nabla^{-1}=\nabla^B$.
For a Lie-Hermitian manifold with compact Lie algebra, we have
\[
 H^r\equiv0\ \Longrightarrow\ R^r=0,
 \qquad r\in(-\infty,-1]\cup\{1\}\cup(3,\infty).
\]
Indeed, set $a_r=(1-r)^2/4$. By \cite[(5)]{ChenZheng2025},
\begin{equation}\label{eq:gauduchon-sym-curvature}
 \widehat R^r=(1-a_r)\widehat R^c+a_r\widehat R^B.
\end{equation}
For any unitary frame with $e_1\in\fh^{1,0}$,
we have $D^1_{ik}=0$ as in the proof of Lemma~\ref{lem:D1-vanishing}.
Lemmas~\ref{lem:sym-curvature} and \ref{lem:trace} then give
\[
\begin{aligned}
 4\sum_i\widehat R^r_{i\bar i1\bar1}
 ={}&(1-a_r)\sum_{i,k}|D^k_{1i}|^2\\
 &-a_r\sum_{i,k}\Bigl(|C^1_{ik}|^2
              +|D^k_{i1}-C^k_{1i}|^2\Bigr).
\end{aligned}
\]
If $H^r\equiv0$, \eqref{eq:polarization} shows that the left-hand side
vanishes. When $r<-1$ or $r>3$,
we have $a_r>1$, so all the sums of squares vanish. In particular,
$D^k_{1i}=0$ for every choice of the unit Cartan vector $e_1$.
The argument in the proof of Theorem~\ref{thm:abelian-flat} then shows
that $\fg$ is abelian, and hence $R^r=0$. The cases $r=\pm1$
follow from Theorems~\ref{thm:main} and \ref{thm:bismut}.

However, the implication fails at $r=3$. On $M=S^1\times SU(2)$, choose a left-invariant unitary frame
$e_1,e_2$ satisfying
\[
\begin{aligned}\relax
 [e_1,e_2]&=e_2,& [e_1,\bar e_1]&=0,\\
 [e_1,\bar e_2]&=-\bar e_2,&
 [e_2,\bar e_2]&=\bar e_1-e_1.
\end{aligned}
\]
Here $C^k_{ij}+D^k_{ij}=0$ for all indices. By
\eqref{eq:connection-coefficients}, the frame is Bismut parallel and
$R^B=0$. Since $a_3=1$, \eqref{eq:gauduchon-sym-curvature}
gives $H^3=H^B\equiv0$. On the other hand,
$\nabla^3=2\nabla^c-\nabla^B$, so \eqref{eq:chern-connection} gives
\(R^3(e_2,\bar e_2)e_1=4e_1\ne0\).
Thus vanishing holomorphic sectional curvature does not imply flatness
for every Gauduchon connection. The trace identity above does not
settle the remaining parameters $-1<r<3$, $r\ne1$.
\end{remark}

\end{document}